\documentclass[12pt,oneside,reqno]{amsart}
\usepackage{amsmath}
\usepackage{orcidlink}
\usepackage{hyperref}
\hypersetup{hidelinks}
\IfFileExists{bbm.sty}{\usepackage{bbm}}{}
\usepackage{amsmath,booktabs}
\usepackage{xcolor}
\usepackage{amssymb}

\makeatletter
\@namedef{subjclassname@2020}{%
  \textup{2020} Mathematics Subject Classification}
\makeatother

\numberwithin{equation}{section}

\newcommand{\Z}{{\mathbb Z}}

\newcommand{\F}{{\mathbb F}}

\newcommand{\p}{{\mathfrak p}}
\newtheorem{thm}{Theorem}[section]
\newtheorem{lem}{Lemma}[section]
\newtheorem{cor}{Corollary}[section]
\newtheorem{prop}{Proposition}[section]
\newtheorem{rmk}{Remark}[section]

\newcommand{\thmref}[1]{Theorem~\ref{#1}}
\newcommand{\propref}[1]{Proposition~\ref{#1}}

\newcommand{\corref}[1]{Corollary~\ref{#1}}

\everymath{\displaystyle}

\begin{document}

\title[consecutive Lehmer non-square non-primitive numbers]{On the existence of consecutive non-square non-primitive Lehmer numbers modulo primes}

\author[B. Misra and B. Roy]{Bikram Misra \orcidlink{0009-0000-5863-2789} and Bidisha Roy}

\address{Bikram Misra and Bidisha Roy\ \newline Department of Mathematics and Statistics, Indian Institute of Technology Tirupati, Yerpedu 517619, India}
\email{bikram.misra@iittp.ac.in,bidisha.roy@iittp.ac.in}



\maketitle
\begin{abstract}
We prove that, with exactly fifteen
exceptions, every odd prime $p$ satisfying
$\phi(p-1)/(p-1)\le 1/3$ admits a pair of consecutive Lehmer numbers
that are both non-squares and non-primitive modulo $p$.
For any odd prime divisor $\ell$ of $p-1$, we obtain an explicit
lower bound for the number of such pairs whose entries are both
$\ell$th powers. 

% We prove the existence of consecutive Lehmer non-square non-primitive pair in the finite field $\F_p$, where $p$ is an odd prime satisfying $p\ge 3\phi(p-1)+1$. 
\end{abstract}

\section{Introduction}
Lehmer's parity problem is a well-known classical theme in number theory. For an odd prime $p$, it asks how often an integer $a$ and its multiplicative inverse $\bar a$ modulo $p$ have opposite parity when both are taken in $\{1,\ldots,p-1\}$. D. H. Lehmer was the first to question the existence of these interesting numbers (see \cite[\textsection F12]{G}). 	
Throughout this article $p$ denotes an odd prime and $q$ denotes an odd prime power.

\medskip

A {\it Lehmer number modulo $p$} is an integer $a$ in $\{1,\ldots,p-1\}$ whose multiplicative inverse $\Bar{a} \pmod p$ within the same range has opposite parity. For example, $2$ is a Lehmer number modulo $5$. However, there are no Lehmer number modulo $3$ and $7$. Thus $\left(1-(-1)^{a+\overline{a}}\right)/2$ is $1$ if $a$ is a Lehmer number modulo $p$ and $0$ otherwise.

\medskip

Over the decades, various aspects of the distribution of primitive and non-primitive roots in finite fields have been investigated. In a series of papers, Cohen \cite{C-85-1st, C-85-2nd, C-85-3rd} proved the existence of consecutive pairs of primitive elements in the field $\F_q$ for $q\neq 2,3,7$. As a generalisation of Cohen's result, the existence of $k$-consecutive primitive roots ($a,a+1,\ldots,a+k-1$ are all primitive roots modulo $p$) has been studied in \cite{COT,JT, TT} for $k\ge 2$. 

\medskip

The concept of Lehmer primitive roots (a primitive root modulo $p$ which is also a Lehmer number modulo $p$) was first introduced by Wang and Wang in \cite{WW}. Later Cohen and Trudgian \cite{CT} obtained an asymptotic estimate for the number of Lehmer primitive roots (LPRs) modulo $p$ and hence showed the existence of LPRs for every prime $p\neq 2,3,7$. 

\medskip

 In \cite{R}, the second author proved a similar asymptotic result for the Lehmer non-primitive roots (LNPRs). In the same article,  the existence of $k$-consecutive Lehmer numbers and $k$-consecutive LPRs modulo prime $p$ were also derived. In \cite[Question~5]{R}, the existence of $k$ consecutive Lehmer non-primitive roots were asked. In this article, we consider the case $k=2$ with the additional condition that both elements be non-squares.
%In this context, we mention that the concept of consecutive non-primitive roots has been studied in \cite{Gun-et-al}. 
% In this context, it is natural to ask the analogous question regarding the existence of consecutive non-primitive pairs in the field $\F_q$. 

\medskip

For a natural number $\ell\ge 2$, an element $a$ in $\F_q^{\times}$ is said to be an ${\ell}$-th power if the congruence $x^{\ell} =a$ has a solution in $\F_q^{\times}$. For $\ell=2$, an $\ell$-th power is called a square. As squares are non-primitive and there exist consecutive non-squares for $q>3$, it is natural to ask when $\F_q$ contains a {\it consecutive pair of non-square non-primitive} (NSNP) elements.

\medskip

In a recent article, Cohen \cite{C} addressed this question under a sufficient condition on $q$. 
%Recently,  showed the existence of a consecutive pair of non-square non-primitive elements in a finite field $\F_q$.
%In this article, we are interested in counting the number of consecutive Lehmer non-square non-primitive elements in a finite field $\F_p$. 
Note that there are $(q-1)/2$ non-zero squares and $\phi(q-1)$  primitive elements in $\F_q$,
where $\phi$ denotes Euler's totient function. Denote
$$
\theta_q:=\frac{\phi(q-1)}{q-1}\leq\frac{1}{2}.
$$ There are $(q-1)(1/2-\theta_q)$ NSNP elements, since every primitive element is a non-square. In particular, if $\theta_q=1/2$, then every non-square is primitive.

\medskip

% then every non-square is primitive. So, the existence of non-square non-primitive elements requires some restriction on $\theta_q$. For the case when $q$ is a prime, say $p$, the best known result for the existence of an NSNP pair is due to Gun et al. \cite{Gun-et-al}. They showed that, for a sufficiently large prime $p$, an NSNP pair exists whenever $\theta_p<1/2-\epsilon$ for any $\epsilon>0$. However, in practice, the prime $p$ can be very large. As Cohen \cite{C} writes, when $\epsilon=1/6$, the argument in \cite{Gun-et-al} seems to require a bound $p>10^{430}$ to ensure the existence of an NSNP pair.

For each fixed $0<\epsilon<1/2$, Gun et al.~\cite{Gun-et-al} showed that an NSNP pair exists for all sufficiently large primes $p$ satisfying $\theta_p<1/2-\epsilon$. As mentioned in \cite{C}, when $\epsilon=1/6$, the argument in \cite{Gun-et-al} seems to require a bound $p>10^{430}$ to ensure the existence of an NSNP pair. Jarso and Trudgian (\cite[Section~1]{C}) proved the existence of an NSNP pair for every prime $p$ with $\theta_p\le 1/4$. In this context, Cohen proved the following. 
\begin{thm} \cite{C}
Let $q$ be an odd prime power. If $\theta_q<{1}/{3}$, then $\F_q$ contains a pair of consecutive non-square non-primitive elements. If $\theta_q={1}/{3}$, then the same conclusion holds except when $q\in\{7,13,19,25,37\}$.
\end{thm}

\medskip

In this article, we discuss the existence of {\it consecutive Lehmer non-square non-primitive} (LNSNP) elements in a finite field $\F_p$. Let $\ell$ be an odd prime divisor of $p-1$. An element $a$ in $\F_p$ is said to be an {\it LNS$\ell$ element} if it is Lehmer, non-square and an $ \ell$-th power. Clearly, LNS$\ell$ elements are also LNSNP, for $\ell\ge 3$.

\medskip

In order to count the consecutive LNSNP pairs in $\F_p^{\times}$, we count the consecutive LNS$\ell$ pairs in $\F_p^{\times}$ for an odd prime $\ell$ dividing $(p-1)$. We prove one of the main results in this article as follows.

% {\color{teal} Are there any existing results which discuss the existence of consecutive LNSNP pairs?}

 \begin{thm}\label{main-thm}
Let $\ell$ be an odd prime divisor of $p-1$ and let $N_{\ell}(p)$ count the consecutive LNS$\ell$ pairs in the field $\F_p$. Then we have
    \begin{align*}
    N_{\ell}(p)\ge\frac{1}{16\ell^2}&\left[p+1-\ell(3-\lambda(-1))-2(\ell-1)(2\ell-1)\sqrt{p}-36\ell^2\sqrt{p}\left(\frac{2}{\pi}\log p+\frac{3.098}{\pi}\right)^2\right].
    \end{align*}
    \end{thm}
From \thmref{main-thm}, we derive the following (weaker) sufficient condition \eqref{suff-cond}, which asserts the existence of an LNS$\ell$ pair.
% \begin{cor}\label{cor:A}
% Let $\ell\ge 3$ be an odd prime dividing $p-1$. If
% \begin{equation}\label{suff-cond}
% \sqrt{p}\ \ge\ 25.037\,\ell^{2}\,\left(\frac{2}{\pi}\log p+\frac{3.098}{\pi}\right)^{4},
% \end{equation}
% then $N_\ell(p)>0$. In particular, $N_\ell(p)>0$ for every prime $p>A(\ell):=10^{15}\,\ell^{5}$.
% \end{cor}

\begin{cor}\label{cor:A}
Let  $\ell\ge 3$ be an odd prime dividing $p-1$ and $p>3 \times10^{7}\,\ell^{5}$. Then we have $N_\ell(p)>0$.
\end{cor}

Applying Theorem \ref{main-thm} and Corollary \ref{cor:A}, we discuss the existence of consecutive LNS$\ell$ pairs in section \ref{section-existence} and obtain another main result in the following. 
\begin{thm}\label{all-cases}
Let $p$ be an odd prime satisfying $\theta_p\leq 1/3$, and let
$\ell$ be the least odd prime divisor of $p-1$.

If $\ell\ge5$, then $\F_p$ contains a consecutive LNS$\ell$ pair
and hence a consecutive LNSNP pair.

If $\ell=3$, then the following hold.
\begin{enumerate}
\item[(i)] For $
 p\in\{7,13,19,31,37,43,61,67,73,97,193,241,283,457,673\}$,
$\F_p$ contains neither a consecutive LNS$3$ pair nor a
consecutive LNSNP pair.

\item[(ii)] For $
 p\in\{127,211,271,313,541,601\}$, $\F_p$ contains a consecutive LNSNP pair but no consecutive
LNS$3$ pair.

\item[(iii)] For every other such prime $p$, $\F_p$ contains
a consecutive LNS$3$ pair and hence a consecutive LNSNP pair.
\end{enumerate}
\end{thm}

\section{Preliminaries: Bounds for Kloosterman sums}
The Kloosterman sums are defined as
\[
 S(m,n,p):=\sum_{a=1}^{p-1}\psi\left(ma+n\overline{a}\right),
\]
where $\psi(a):=e^{2\pi ia/p}$ and $m,n\in\Z$. To estimate these, we first recall the following result of Fu and Wan. For that, let $q$ be a power of $p$, $d$ a positive integer, $\F$ an algebraic closure of $\F_p$ and $\ell$ a prime distinct from $p$. Let $\sigma$ fix $t$ and raise coefficients to the $ q$-th power.

\begin{thm}({\cite[Theorem~5.6]{FW}{\color{black}, as corrected in \href{https://arxiv.org/abs/1303.3650v3}{Theorem~4.6 of the revised preprint}.}})\label{fu-wan}

Let $f(t),g(t)\in\mathbb{F}_{q^d}(t)$ be rational functions. Write
$f(t)=\prod_{j=1}^{k}f_j(t)^{n_j}$, where
$f_j(t)\in\mathbb{F}_{q^d}[t]$ are irreducible polynomials and $n_j$ are non-zero integers. Let
$D_1=\sum_{j=1}^{k}\deg(f_j)$, let $D_2=\max(\deg(g),0)$, let $D_3$ be the degree of the denominator of $g(t)$ and let $D_4$ be the sum of degrees of those irreducible polynomials dividing the denominator of $g$, but distinct from $f_j(t)$ $(j=1,\ldots,k)$. Let
$\chi:\mathbb{F}_{q^d}^{*}\to\bar{\mathbb{Q}}_\ell^{*}$ be a multiplicative character of $\mathbb{F}_{q^d}$, and let
$\psi_q:\mathbb{F}_q\to\bar{\mathbb{Q}}_\ell^{*}$ be {\color{black}the canonical} additive character of $\mathbb{F}_q$. Suppose that
$\operatorname{Tr}_{\mathbb{F}_{q^d}/\mathbb{F}_q}(g)=\sum_{i=0}^{d-1}\sigma^i(g)$ is not of the form
$r(t)^{\color{black}p}-r(t)$ in $\mathbb{F}(t)$. Then we have the estimate
\[
 \left|\sum_{a\in\mathbb{F}_q,\,f(a)\ne0,\infty,\,g(a)\ne\infty}
 \chi(f(a))\psi_q\big(\operatorname{Tr}_{\mathbb{F}_{q^d}/\mathbb{F}_q}(g(a))\big)\right|
 \le (d(D_1+D_3+D_4)+D_2-1)\sqrt{q}.
\]
\end{thm}

\smallskip

We apply \thmref{fu-wan} with $q=p$, $d=1$ and $\psi_p=\psi$. For $p\nmid mn$, take $f(t)=t$ and $g(t)=mt+n/t$. Then $\operatorname{Tr}_{\F_p/\F_p}(g)=g$. Each $g(t)$ below has a simple pole, whereas every pole of $r(t)^p-r(t)$ has order divisible by $p$. Since $f_1(t)=t$ is also the denominator of $g$ and the pole at infinity is simple. Therefore,  we get $D_1=D_2=D_3=1$ and $D_4=0$. 

\smallskip

Taking $\chi$ to be the principal character gives Weil's bound

\begin{equation}\label{weil-bound}
 |S(m,n,p)|\le 2\sqrt p.
\end{equation}
For any multiplicative character $\chi$ modulo $p$, the same choice with $m=j$, $n=k$ and $j,k\in\F_p^*$ gives the following bound.
\begin{equation}\label{CM-1}
 \left|\sum_{a=1}^{p-1}\chi(a)\psi(ja+k\overline{a})\right|\le 2\sqrt p.
\end{equation}

\smallskip

Further, we consider $\chi_1,\chi_2$ as multiplicative characters modulo $p$ and choose a generator $\chi$ of the character group such that $\chi_1=\chi^u$, $\chi_2=\chi^v$ with $1\le u,v\le p-1$. For $f(t)=t^u(t+1)^v$, we have $\chi(f(a))=\chi_1(a)\chi_2(a+1)$ for $a\ne0,-1$. The distinct factors $f_1(t)=t$ and $f_2(t)=t+1$ give $D_1=2$. In each case below the denominator of $g$ divides $t(t+1)$, so $D_4=0$. Thus the sum runs from $1$ to $p-2$ and \thmref{fu-wan} gives the bound $(1+D_2+D_3)\sqrt p$.

\smallskip

For $j,k\in\F_p^*$, take $g(t)=jt+k/t$. Its denominator is $t$ and it has a simple pole at infinity. Hence $D_2=D_3=1$ and

\begin{equation}\label{CM-2}
 \left|\sum_{a=1}^{p-2}\chi_1(a)\chi_2(a+1)\psi(ja+k\bar a)\right|\le 3\sqrt p.
\end{equation}
Next take $g(t)=j(t+1)+k/(t+1)$ with $j,k\in\F_p^*$. The denominator is $t+1$ and the pole at infinity is simple. Again $D_2=D_3=1$, giving
\begin{equation}\label{CM-3}
 \left|\sum_{a=1}^{p-2}\chi_1(a)\chi_2(a+1)
 \psi\big(j(a+1)+k\overline{a+1}\big)\right|\le 3\sqrt p.
\end{equation}

\smallskip

Next, for $h_1,h_2\in\F_p$ and $k_1,k_2\in\F_p^*$,  we consider
\[
 g(t)=h_1t+h_2(t+1)+\frac{k_1}{t}+\frac{k_2}{t+1}.
\]
Since $k_1k_2\ne0$, the denominator in lowest terms is $t(t+1)$, so $D_3=2$. The pole at infinity is simple when $h_1+h_2\ne0$ and absent otherwise. Thus $D_2\le1$ and

\begin{equation}\label{CM-4}
 \left|\sum_{{\color{black}a=1}}^{{\color{black}p-2}}\chi_1(a)\chi_2(a+1)
 \psi\left(\color{black}{h_1a}+h_2(a+1)+k_1\overline{a}+k_2\overline{(a+1)}\right)\right|\le \color{black}{4\sqrt p}.
\end{equation}
\begin{rmk}\label{A13}
    If $h_1+h_2=0$, then $D_2=0$ and the bound in \eqref{CM-4} improves to $3\sqrt p$.
\end{rmk}
    
\smallskip

\begin{rmk}\label{required for last section?}
    For futher generality, if we consider \[
 g(t)=ht+\frac{j}{t}+\frac{k}{t+1},
\]
where exactly $r\ge1$ of $h,j,k\in\F_p$ are nonzero. Each nonzero coefficient contributes one simple pole, at $\infty$, $0$ or $-1$, respectively. Thus $D_2+D_3=r$, and \thmref{fu-wan} gives
\begin{equation}\label{mixed}
 \left|\sum_{a=1}^{p-2}\chi_1(a)\chi_2(a+1)
  \psi\big(ha+j\bar a+k\overline{a+1}\big)\right|
 \le (1+r)\sqrt p.
\end{equation}
\end{rmk}

\section{Proof of Theorem \ref{main-thm}}\label{section-thm-proof}

Let $\lambda$ denote the quadratic character of $(\mathbb{Z}/p\mathbb{Z})^{\times}$ and $\eta$ denote a multiplicative character of order $\ell$. We extend both $\lambda$ and $\eta$ to $\mathbb{Z}/p\mathbb{Z}$ by setting $\lambda(0)=\eta(0)=0$. Following the notation of \cite{C}, here we define 
	$$
	f_{\ell}(a):=\frac{1}{2\ell}\left(1-\lambda(a)\right)\sum_{i=0}^{\ell-1}\eta^{i}(a).
	$$
	Note that the function $f_{\ell}$ acts as the characteristic function of the NS$\ell$ elements i.e., non-squares that are $\ell$th powers. 
	%This follows from the orthogonality of the 
		Hence, the function 
	$$
	f(a):=\frac{1}{2}\left(1-(-1)^{a+\overline{a}}\right)f_{\ell}(a)\color{black}{\quad(a\ne0),\qquad f(0):=0,}
	$$
	defines the characteristic function of LNS$\ell$ elements. We are interested in the sum 
	$$
	N_{\ell}(p):=\sum_{a=1}^{p-2}f(a)f(a+1).
	$$
	If we denote $a_j:=(-1)^{a+j+\overline{a+j}}$ for $j\in \{0,1\}$, then we have
	\begin{align*}
	N_{\ell}(p)&=\frac{1}{16 \ell^2}\sum_{a=1}^{p-2}\left(1-\lambda(a)\right)\left(1-\lambda(a+1)\right) \times\left(\sum_{i=0}^{\ell-1}\eta^{i}(a)\right)\left(\sum_{j=0}^{\ell-1}\eta^{j}(a+1)\right)
       \,(1-a_0)(1-a_1).
	\end{align*}
    % Note that 
    % $$
    % N_{\ell}(p)=\sum_{1\le i,j\le \ell-1}N_{\ell}(i,j)
    % $$
	 By writing $N_{\ell}(p)$ as
	$$
	N_{\ell}(p)=\left(\frac{1}{4\ell}\right)^2\left(S(1)-S(a_0)-S(a_1)+S(a_0a_1)\right),
	$$
	where
	\begin{equation}\label{def-S(beta)}
	S(\beta):=\sum_{a=1}^{p-2}\left(1-\lambda(a)\right)\left(1-\lambda(a+1)\right)\left(\sum_{i=0}^{\ell-1}\eta^{i}(a)\right)\left(\sum_{j=0}^{\ell-1}\eta^{j}(a+1)\right)\beta,
	\end{equation}
	for $\beta=1,a_0,a_1,a_0a_1.$ Note that for $a=0,-1$, we have $f_{\ell}(a)f_{\ell}(a+1)=0$. We now discuss the sums $S(1),S(a_0),S(a_1),S(a_0a_1)$ individually. 
    % { We Show that $S(a_0), S(a_1), S(a_0a_1)$ all contribute in the error}
    \subsection{Treatment of $S(1)$}
	The sum $S(1)$ has been discussed in \cite[Section 2]{C}. In particular, we state \cite[Theorem 2.1]{C}. However, there seems to be a typo in the statement of \cite[Theorem 2.1]{C}, although the proof is correct. 
        \begin{lem}\label{S(1)}
    For an odd prime $\ell$ dividing ${\color{black}p}-1$, we have 
    \begin{equation}\label{expression-S(1)}
    S(1)\ge {{\color{black}p}+1-\ell(3-\lambda(-1))-2(\ell-1)(2\ell-1)\sqrt{\color{black}p}}.
    \end{equation}
    \end{lem}
    \begin{proof}
    Here we give a brief sketch of the proof. For two multiplicative characters $\chi_1$ and $\chi_2$ modulo $p${\color{black}, each extended by zero at $0$}, the Jacobi sum $J(\chi_1,\chi_2)$ is defined as 
    $$
    J(\chi_1,\chi_2):=\sum_{\alpha\in\F_{\color{black}p}}\chi_1(\alpha)\chi_2(1-\alpha).
    $$ Note that $\eta(-1)=1$ and by replacing $a$ by $-\alpha$, we get
    $$
    S(1)=\sum_{i,j=0}^{\ell-1}S(i,j),
    $$
    where 
    $$
    S(i,j):=J(\eta^i,\eta^j)-\lambda(-1)J(\lambda\eta^i,\eta^j)-J(\eta^i,\lambda\eta^j)+\lambda(-1)J(\lambda\eta^i,\lambda\eta^j).
    $$
    We now compute $S(1)$ by estimating the contribution from the following blocks. We first note that 
    $$
    S(0,0)={\color{black}p}-2+\lambda(-1).
    $$
    For $1\le j\le \ell-1$, we have $|S(0,j)|\le 2\sqrt{\color{black}p}$. Hence, these terms together contribute
    $$
    \left|\sum_{1\le j\le \ell-1}S(0,j)\right|\le 2(\ell-1)\sqrt{\color{black}p}.
    $$
    For $1\le i\le \ell-1$, we have $|S(i,0)-(\lambda(-1)-1)|\le 2\sqrt{\color{black}p}$. Summing over $i$ and applying the triangle inequality, we obtain
    $$
    \left|\sum_{1\le i\le \ell-1}S(i,0)-(\ell-1)(\lambda(-1)-1)\right|\le 2(\ell-1)\sqrt{\color{black}p}.
    $$
    We now assume $1\le i,j\le \ell-1$. When $i+j\equiv 0 \bmod{\ell}$, we have 
    $$
    \left|\sum_{\substack{1\le i,j\le \ell-1\\ i+j\equiv 0 \bmod{\ell}}}S(i,j)+2(\ell-1)\right|\le 2(\ell-1)\sqrt{\color{black}p},
    $$
    and for the remaining terms, i.e., $i+j\not\equiv 0 \bmod{\ell}$, we get
    $$
    \left|\sum_{\substack{1\le i,j\le \ell-1\\ i+j\not\equiv 0 \bmod{\ell}}}S(i,j)\right|\le 4(\ell-1)(\ell-2)\sqrt{\color{black}p}.
    $$
    Putting these all together, we obtain \eqref{expression-S(1)}.
    \end{proof}
    \subsection{Treatment of $S(a_0)$}
    For $r,s \in (\Z/p\Z)^{\times}$, let $\delta(r=s)$ denote the Kronecker delta function. We adapt the approach of Cohen and Trudgian \cite{CT} and use the orthogonality of additive characters to express the term $(-1)^{a+\bar{a}}$ as follows. 
    \begin{align*}
    a_0&=(-1)^{a+\bar{a}}=\left(\sum_{u=1}^{p-1}(-1)^u.\delta(u=a)\right)\left(\sum_{v=1}^{p-1}(-1)^v.\delta(v=\bar{a})\right)\\
    &=\left(\sum_{u=1}^{p-1}(-1)^u.\left(\frac{1}{p}\sum_{h=0}^{p-1}\psi\left({h(a-u)}\right)\right)\right)
    \left(\sum_{v=1}^{p-1}(-1)^v\left(\frac{1}{p}\sum_{k=0}^{p-1}\psi\left({k(\bar{a}-v)}\right)\right)\right)\\
    &=\sum_{h=0}^{p-1}\sum_{k=0}^{p-1}\psi\left({ha+k\bar{a}}\right)\left(\frac{1}{p}\sum_{u=1}^{p-1}(-1)^{u}\psi\left({-hu}\right)\right)\left(\frac{1}{p}\sum_{v=1}^{p-1}(-1)^{v}\psi\left({-kv}\right)\right).
    \end{align*}
    Note that we can consider the outer sums over $1\le h,k\le p-1$, as the summands corresponding to $h=0$ and $k=0$ are $0$ respectively. Hence, we get
    \begin{equation}\label{description-a_0}
    a_0=\sum_{h=1}^{p-1}\sum_{k=1}^{p-1}B(h)B(k)\psi\left(ha+k\bar{a}\right),
    \end{equation}
    where
    $$
    B(h):=\frac{1}{p}\sum_{u=1}^{p-1}(-1)^{u}\psi\left(-hu\right).
    $$
    % Note that $B(h)$ is a geometric sum, doing a calculation, which is similar to our previous article, we get
    % $$
    % T(h):=\sum_{h=1}^{p-1}|B(h)|\le \log p+2.
    % $$
    From \cite[Lemma 1]{CT}, it follows that
    \begin{equation}\label{A4}
    \sum_{h=1}^{p-1}|B(h)|\le \frac{2}{\pi}\left(1+\frac{1.549}{\log p}\right)\log p= \frac{2}{\pi}\log p+\frac{3.098}{\pi}.
    \end{equation}
    Applying \eqref{description-a_0}, we have
	\begin{align*}
	S(a_0)=&\sum_{i=0}^{\ell-1}\sum_{j=0}^{\ell-1}\sum_{h=1}^{p-1}\sum_{k=1}^{p-1}B(h)B(k)\sum_{a}\left(1-\lambda(a)\right)\left(1-\lambda(a+1)\right)\eta^{i}(a)\eta^{j}(a+1)\psi\left({ha+k\bar{a}}\right)\\
    =&\sum_{i=0}^{\ell-1}\sum_{j=0}^{\ell-1}\sum_{h=1}^{p-1}\sum_{k=1}^{p-1}B(h)B(k)\sum_{s,t\in\{0,1\}}(-1)^{s+t}\sum_{a}(\lambda^s\eta^i)(a)(\lambda^t\eta^j)(a+1)\psi\left({ha+k\bar{a}}\right).
    \end{align*}
    Taking absolute value of both the sides, from \eqref{CM-2} we have
    $$
    \left|\sum_{a}(\lambda^s\eta^i)(a)(\lambda^t\eta^j)(a+1)\psi\left({ha+k\bar{a}}\right)\right|\le 3p^{1/2}
    $$
    for all $0\le s,t\le 1$, $0\le i,j\le \ell-1$ and $1\le h,k\le p-1$. Hence, we get
    \begin{align*}
     |S(a_0)|\le&12\ell^2p^{1/2}\left(\frac{2}{\pi}\log p+\frac{3.098}{\pi}\right)^2.
    \end{align*}
    
    \subsection{Treatment of $S(a_1)$}
    Contribution for $S(a_1)$ is same as $S(a_0)$, by symmetry, where we used the bound from \eqref{CM-3}, similar to the bound of \eqref{CM-2}.
    
    \subsection{Treatment of $S(a_0a_1)$}
    Here we note that 
    $$
    a_0a_1=(-1)^{a+(a+1)+\overline{a}+\overline{(a+1)}}=-(-1)^{\overline{a}+\overline{(a+1)}}.
    $$
    Following a similar argument, we get 
    $$
    S(a_0a_1)=\sum_{i=0}^{\ell-1}\sum_{j=0}^{\ell-1}\sum_{h=1}^{p-1}\sum_{k=1}^{p-1}B(h)B(k)\sum_{s,t\in\{0,1\}}(-1)^{1+s+t}\sum_{a}(\lambda^s\eta^i)(a)(\lambda^t\eta^j)(a+1)\psi\left({h\overline{a}+k\overline{(a+1)}}\right)
    $$
    As observed in Remark \ref{A13}, the $a$-sum in the above summation is bounded above by $3p^{1/2}$. 
    
    Therefore, we get
    $$
    \left|S(a_0a_1)\right|\le 12\ell^2p^{1/2}\left(\frac{2}{\pi}\log p+\frac{3.098}{\pi}\right)^2.
    $$
    Putting these all together, we get \thmref{main-thm}. 
\section{Proof of corollary \ref{cor:A}}
Let us assume that 
$$
y=\frac{2}{\pi}\log p+\frac{3.098}{\pi}.
$$
So, we have $y\ge({2}/{\pi})\log 3+{3.098}/{\pi}>1.685$. As $\lambda(-1)$ is either $1$ or $-1$, we note that 
\begin{align*}
2(\ell-1)(2\ell-1)\sqrt{p}+36\ell^2 y^2\sqrt{p}\,+\ell\bigl(3-\lambda(-1)\bigr)\le \ell^2\sqrt{p}\,\bigl(4+36y^2\bigr)+4\ell.
\end{align*}
Hence, from Theorem \ref{main-thm} we have
\[
16\ell^2N_\ell(p)\ \ge\ p+1-4\ell-4\ell^2\sqrt{p}-36\ell^2y^2\sqrt{p}.
\]
Moreover, if $p$ satisfies the following condition, 
 \begin{equation}\label{suff-cond}
 \sqrt{p}\ \ge\ 37.658\,\ell^{2}\,\left(\frac{2}{\pi}\log p+\frac{3.098}{\pi}\right)^{2},
 \end{equation}
then we have $p\ge 37.658\ell^2y^2\sqrt{p}$. Therefore
\begin{align*}
  16\ell^2N_\ell(p) \ge\ \ell^2\sqrt{p}\,\left(1.658 y^2-4\right)+1-4\ell > \frac{11}{9}\ell^2+1-4\ell \geq 0,
\end{align*}
% {\color{teal} 
% We need to find a condition $p\ge a\ell^2y^2\sqrt{p}$, i.e., $\sqrt{p}\ge a\ell^2y^2$ for some $a>0$, such that 
% $$
% 16\ell^2N_\ell(p) \ge\ \ell^2\sqrt{p}\,\left((a-36)y^2-4\right)+1-4\ell\ge\ \frac{11}{9}\ell^2+1-4\ell\ >0
% $$
% }
% { \textbf{Idea} is to write a quadratic in $\ell$ which will be $\ge 0$ for $\ell\ge 3$. Let the quadratic be $b\ell^2+1-4\ell$ for some $b\in \R$. We need $b\ell^2+1-4\ell\ge 0$, i.e., $b\ge (4\ell-1)/\ell^2$. The function $(4x-1)/x^2$ is decreasing and hence attains its maximum at $x=3$ on the domain $[3,\infty)$. So, $b$ can be chosen as $11/9$.}
% { Now we need to choose $a\in\R$ such that the polynomial $\sqrt{3}\left((a-36)y^2-4)\right)$ on the domain $[1.685,\infty)$ has a minima at $1.685$ and $={11}/{9}$ for $y=1.685$. This gives the choice $a\approx 37.658$.} 
% {{Note that, $1.658y^2-4$ is increasing for $y\ge1.685$ and its value at $1.685$ exceeds $0.707$.
as 
\[
  \sqrt p\,(1.658y^2-4)>0.707\sqrt3>11/9.
\]
The above quadratic polynomial equals $(\ell-3)(11\ell-3)/9$, which vanishes only at $\ell=3$ and $3/11$.

Next, we write $t=\log p$, $u=\log\ell\ (\ge\log 3)$ and consider the function 
$$
\Phi(t):=\frac{t}{2}-2\log\left(\frac{2}{\pi}t+\frac{3.098}{\pi}\right).
$$
Equation \eqref{suff-cond} is equivalent to
$$
\Phi(t)\ge\log 37.658+2u.
$$
Also, for $t>2.451$, we have 
$$
\Phi'(t)=\frac12-\frac{2}{t+1.549}>0.
$$

If $p>3 \times 10^7 \ell^{5}$, then $t>t_0:=\log 3 +7 \log 10+5u$, which is $>2.451$ as $u\ge \log 3$. Consequently, we have $\Phi(t)>\Phi(t_0)$.
So it is enough to show that
\[
\Delta(u):=\Phi(t_0)-\log 37.658-2u
% The constant is 25.037 before subtracting the fourth-power error.
\]
is non-negative for $u\ge\log 3$. As a function of $u$, we have 
$$
\Delta'(u)=\frac{1}{2}-\frac{10}{\log 3 + 7 \log 10+5u+1.549}>0,
$$ 
as $\log 3+ 7\log 10+5u+1.549\geq \log 3+7 \log 10+5\log 3+1.549 \approx 24.259$.
So we conclude that 
$\Delta(u)\ge\Delta(\log 3)\approx 0.055>0$. \qed

% \section{Proof of Theorem \ref{all-cases}}\label{section-existence}

% {\begin{thm}\label{all-cases}
% Let $p$ be an odd prime with $\theta_p\leq 1/3$, and let $\ell$ be the least odd prime divisor of $p-1$. Then $\F_p$ contains a consecutive LNSNP pair except precisely when
% \[
%  p\in\{7,13,19,31,37,43,61,67,73,97,193,241,283,457,673\}.
% \]
% The field $\F_p$ contains a consecutive LNS$\ell$ pair except for the above fifteen primes and the six further primes
% \[
%  127,\ 211,\ 271,\ 313,\ 541,\ 601.
% \]
% All twenty-one exceptional primes have $\ell=3$.
% \end{thm}}
\section{Proof of Theorem \ref{all-cases}}\label{section-existence}
We now discuss the existence of a consecutive LNS$\ell$ pair in the field $\F_p$, when $\ell$ is the  least odd prime divisor of $p-1$.
 We first derive lower bounds for $p-1$ from the condition $\theta_p\leq 1/3$. We then use these bounds in the proof of \thmref{all-cases}.
%Note that, by definition, $0<\theta_p<1$. Hence, we want to state a condition of the form $\theta_p\le\alpha$ for some $\alpha<1$. We would like to state the condition, for the largest possible value of $\alpha$. 

\begin{prop}\label{thm-41}\label{THM-17}
Suppose $\ell\ge13$ is the least odd prime divisor of $p-1$. Then 
the field $\F_p$ contains a  consecutive LNS$\ell$ pair provided $\theta_p\le{1}/{3}$. 
\end{prop}
\begin{proof}
For the proof, we follow the arguments of \cite[Theorem 3.4]{C}.
 In the following products $p'$ runs over primes.

If $p-1$ had at most nine distinct odd prime divisors, then, since $\ell\ge13$, we would have
\begin{equation}\label{A5}
\theta_p
=\frac{\phi(p-1)}{p-1}
=\frac12\prod_{\substack{p'\mid p-1\\p'>2}}\left(1-\frac1{p'}\right)
\ge\frac12\prod_{13\le p'\le43}\left(1-\frac1{p'}\right)
=0.341012\ldots>\frac13,
\end{equation}
a contradiction. Thus $p-1$ has at least ten distinct odd prime divisors.
The first five are at least $\ell$, and the next five are at least $31$, since the only primes in $[13,31)$ are $13,17,19,23$ and $29$. Hence
\begin{equation}\label{A3}
 p-1\ge 2\ell^5\cdot31^5
 =57\,258\,302\,\ell^5>3\times10^7\,\ell^5.
\end{equation}

Therefore, by \corref{cor:A}, we conclude that there is a consecutive LNS$\ell$ pair.
\end{proof}
\medskip
Next, we reduce the proof of \thmref{all-cases} to a finite search. 
\begin{proof}[Proof of \thmref{all-cases}]
Let $\theta_p\le1/3$ and let $\ell$ be the least odd prime divisor of $p-1$. By \propref{THM-17}, it remains to consider $\ell=3,5,7,11$.

Write the odd primes as $3=\ell_1<\ell_2<\cdots$.
For $\ell=\ell_r$, let $s\ge r$ be the least index such that
$$
\frac12\prod_{\ell_r\le p'\le \ell_s}\left(1-\frac1{p'}\right)\le\frac13.
$$
If $p-1$ had fewer than $s-r+1$ distinct odd prime divisors, then, as in \eqref{A5}, we would have $\theta_p>1/3$. Thus $p-1$ is at least twice the product of the primes used. Adding $1$ gives the lower bounds for $p$ in Table~\ref{tab:Tell-short}.

By \corref{cor:A}, we need only check the primes $p<3\times10^7\,\ell^5$ in these four cases, since $3\times10^7\,\ell^5$ is composite.

\begin{table}[!ht]
\centering
\small
\renewcommand{\arraystretch}{1.12}
\caption{Lower bounds for $p$ and the finite search when $\theta_p\le1/3$}
\label{tab:Tell-short}
\begin{tabular*}{\linewidth}{@{\extracolsep{\fill}}r r r r r@{}}
\toprule
$\ell$ & Last prime $\ell_s$ & Lower bound for $p$ & $3\times10^7\,\ell^5$ & Primes checked \\
\midrule
$3$ & $3$ & $7$ & $7\,290\,000\,000$ & $168\,290\,904$ \\
$5$ & $11$ & $771$ & $93\,750\,000\,000$ & $32\,886\,796$ \\
$7$ & $19$ & $646\,647$ & $504\,210\,000\,000$ & $389\,209$ \\
$11$ & $37$ & $70\,673\,696\,523$ & $4\,831\,530\,000\,000$ & $91$ \\
\bottomrule
\end{tabular*}
\end{table}

\bigskip

For each $\ell=3,5,7,11$, we used a sieve to find all primes
$p<3\times10^7\,\ell^5$ for which $\ell$ is the least odd prime
divisor of $p-1$ and $3\phi(p-1)\le p-1$. The last column of
Table~\ref{tab:Tell-short} gives the number of such primes.

For each such prime $p$, we searched for an integer $1\le a\le p-2$
such that both $x=a$ and $x=a+1$ satisfy
\[
 x+\bar x\equiv1\pmod2,\qquad
 x^{(p-1)/(2\ell)}\equiv-1\pmod p.
\]
The first condition means that $x$ is a Lehmer number, and the second
is equivalent to $x$ being a non-square and an $\ell$th power.
We recorded $p$ as an exception only after checking every $1\le a\le p-2$.

For $\ell=5,7,11$, we found a consecutive LNS$\ell$ pair for every
prime checked. For $\ell=3$, exactly $21$ primes admitted no consecutive
LNS$3$ pair, i.e., $N_3(p)=0$.

Every LNS$\ell$ pair is an LNSNP pair.  Observe that the two entries of an LNSNP pair need
not both be cubes. Therefore, it remains to consider
only these $21$ primes. We used  Python to search for consecutive
Lehmer non-squares elements, each of multiplicative order less than $p-1$. Our  Python code ran on a standard laptop in less than 3 hours.

Exactly six of the $21$ primes admit a consecutive LNSNP pair.
We give one such pair for each of them.
\[
\begin{array}{c|cccccc}
 p & 127 & 211 & 271 & 313 & 541 & 601\\ \hline
 (a,a+1)&(27,28)&(32,33)&(12,13)&(135,136)&(203,204)&(175,176)
\end{array}
\]
The remaining fifteen primes admit no consecutive LNSNP pair. They are
\[
 7,\ 13,\ 19,\ 31,\ 37,\ 43,\ 61,\ 67,\ 73,\ 97,\ 193,\ 241,\ 283,\ 457,\ 673.\qedhere
\]
\end{proof}

\section{Concluding remarks}\label{opt}
 As earlier, let $\ell$ be the least odd prime divisor of $p-1$. \thmref{all-cases} gives two sharp bounds, though it is just an observation.

\begin{cor}\label{sharp}
If $\theta_p<4/15$, then $\F_p$ contains a consecutive LNSNP pair.
If $\theta_p<8/35$, then $\F_p$ contains a consecutive LNS$\ell$ pair.
Both bounds are sharp.
\end{cor}

\begin{proof}

Since both bounds are below $1/3$, it suffices to consider the exceptions
in \thmref{all-cases}. Among the fifteen primes as mentioned in Theorem \ref{all-cases} with no consecutive
LNSNP pair, $\theta_p$ attains its minimum $4/15$  for the primes $p=31,61,241$.
Among all twenty-one primes with no consecutive LNS$\ell$ pair,
the minimum is $8/35$ for  $p=211$.
\end{proof}

\medskip

The bound $8/35$ in \corref{sharp} is sharp when no restriction is
placed on $\ell$. However, all the exceptions in \thmref{all-cases}
have $\ell=3$. Thus, for $\ell\ge5$, that theorem already guarantees
a consecutive LNS$\ell$ pair whenever $\theta_p\le1/3$.

\medskip

Our aim is to extend this conclusion to primes with $\theta_p>1/3$.
We will show that $\F_p$ contains a consecutive LNS$\ell$ pair if the following
\eqref{cond:ell17} or \eqref{cond:ell23} holds. Here $p'$ runs over primes.
\begin{align}
 \ell\ge17 \quad &\text{and}\quad
 \frac13<\theta_p\le\frac12\prod_{17\le p'\le37}
 \left(1-\frac1{p'}\right)=0.3876815\ldots,\label{cond:ell17}\\
 \ell\ge23 \quad &\text{and}\quad
 \frac13<\theta_p\le\frac12\prod_{23\le p'\le43}
 \left(1-\frac1{p'}\right)=0.4143260\ldots.\label{cond:ell23}
\end{align}

\medskip
By \corref{cor:A}, it suffices to consider primes $p<3\times10^7\ell^5$.
At first, we observe that, for $\ell\ge31$, no such prime satisfies
\eqref{cond:ell17} or \eqref{cond:ell23}.  To see that, if $p-1$ had at most eight distinct odd prime divisors, then
by \eqref{A5},
\[
 \theta_p\ge\frac12\prod_{31\le p'\le61}
 \left(1-\frac1{p'}\right)=0.4165548\ldots,
\]
which exceeds the upper bounds in \eqref{cond:ell17} and \eqref{cond:ell23}. Hence $p-1$ has at least nine
distinct odd prime divisors. For $\ell=31$, the nine smallest possible odd prime
divisors of $p-1$ are the primes from $31$ to $67$. Hence
\[
 p-1\ge2\prod_{31\le p'\le67}p'>3\times10^7\cdot31^5.
\]
For $\ell\ge37$, the first five distinct odd prime divisors are at
least $\ell$. Since there are only five primes from $37$ to $53$,
the next four are at least $59,61,67$ and $71$, respectively. Thus
\[
 p-1\ge2\ell^5\cdot59\cdot61\cdot67\cdot71
 =34\,240\,886\,\ell^5>3\times10^7\ell^5.
\]
Both inequalities do not satisfy $p<3\times10^7\ell^5$.

It remains to check primes $p<3\times10^7\ell^5$ for $\ell=17,19,23,29$.

By \eqref{A5}, neither \eqref{cond:ell17} nor \eqref{cond:ell23} can hold
if $p-1$ has fewer than six distinct odd prime divisors.

Using Python, we listed all primes in this range satisfying
\eqref{cond:ell17} or \eqref{cond:ell23}.
We found $7\,381$ primes with $\ell=17$ and $3$ with $\ell=19$.
For $\ell=23$ and $\ell=29$, the counts were $7\,060$ and $47$,
respectively.

We applied the test in Section~\ref{section-existence} to all
$14\,491$ primes and found a consecutive LNS$\ell$ pair in every case.

\medskip
 By the above discussion, one can naturally ask the following question.\\
\noindent\textit{Question.}
For $\ell\ge17$, how far can we increase the upper bound on $\theta_p$
in \eqref{cond:ell17} and still guarantee a consecutive LNS$\ell$ pair?

\section{Acknowledgment}
The first author acknowledges the support of the Department of Mathematics and Statistics, IIT Tirupati for the wonderful working environment. The authors would like to thank agencies for the grants with numbers IFA-23 MA 190 and 
ANRF/ECRG/2025/003044/PMS.

\section{Declaration}
There is no competing interests and no conflict of interests to declare.

\end{document}